\documentclass[11pt]{amsart}
\usepackage{amsmath,amssymb,amsthm}
\usepackage[margin=1.15in]{geometry}
\usepackage{enumitem}
\usepackage{xcolor}
\usepackage[colorlinks=true,linkcolor=blue,citecolor=blue,urlcolor=blue]{hyperref}
\usepackage[color=yellow!30]{todonotes}

\usepackage{mathrsfs}

\newtheorem{theorem}{Theorem}[section]
\newtheorem{lemma}[theorem]{Lemma}

\theoremstyle{definition}

\newcommand{\fin}{\mathrm{fin}}

\newcommand{\p}{\mathcal{P}}

\title{$\p(\omega)/\fin\not\simeq \p(\omega_1)/\fin$}
\author{M\'{a}rk Po\'{o}r}
\address{Kobe University, Faculty of Systems and Information Sciences, Japan}
\email{sokmark@people.kobe-u.ac.jp}
\author{Jing Zhang}
\address{Department of Mathematics, University of North Texas, 1155 Union Circle \#311430, Denton, TX 76203-5017, USA}
\email{jing.zhang2@unt.edu}
\date{}

\begin{document}
\maketitle
\begin{abstract}
We show that $\p(\omega)/\fin$ and
$\p(\omega_1)/\fin$ are not isomorphic in ZFC.
\end{abstract}

The Katowice problem asks whether it is consistent that $\omega^*$ and
$\omega_1^*$ are homeomorphic, where $\kappa^*$ denotes the
\v{C}ech--Stone remainder of the discrete space $\kappa$.
By Stone duality this amounts to asking whether $\p(\omega)/\fin$ and
$\p(\omega_1)/\fin$ can be isomorphic (see \cite[Problems~1 and~$1'$]{Ny}).
Here $\fin$ denotes the ideal of finite sets. 
For more information on the Katowice problem and its history, we refer the reader to \cite{Ch11} and the references therein.

Suppose for the sake of contradiction that there is an isomorphism
$\Phi:\p(\omega_1\times\omega)/\fin\longrightarrow\p(\omega)/\fin$.
Slightly abusing notations, we also use $\Phi$ for its lifting. We write $A=^*B$ if $A\triangle B$
is finite. For $B\subseteq\omega$, let
$\Phi^{-1}(B)(\alpha)=\{n\in\omega:(\alpha,n)\in\Phi^{-1}(B)\}$.

For each $\alpha<\omega_1$ and $n\in\omega$, let
\[
 C_\alpha=\{\alpha\}\times\omega,\qquad
 S_\alpha=\Phi(C_\alpha),\qquad
 R_n=\Phi(\omega_1\times\{n\}).
\]
For an earlier use of these two families, see \cite[Sections~2 and~3]{CDHV}.
Each $S_\alpha$ is infinite and meets each $R_n$ in a finite set.
We may without loss of generality assume that $\langle R_n: n\in \omega\rangle$ forms a partition of $\omega$. For $x\subseteq\omega$, let
$R(x)=\bigcup_{n\in x}R_n$.

\begin{lemma}\label{lemma:Rx}
For each $x\subseteq\omega$ there is a $\delta_x<\omega_1$ such that
$\Phi^{-1}(R(x))(\alpha)=x$ for all $\alpha>\delta_x$.
\end{lemma}

\begin{proof}
For each $n\in\omega$, $R_n\cap R(x)$ is $R_n$ if $n\in x$ and is
empty otherwise. Thus if $n\in x$, $\omega_1\times \{n\}\subseteq^*\Phi^{-1}(R(x))$ and if $n\not\in x$, $\omega_1\times \{n\}\cap \Phi^{-1}(R(x))=^* \emptyset$. As a result, for all large enough $\alpha$ and $n\in \omega$, $n\in x$ iff $(\alpha,n)\in \Phi^{-1}(R(x))$, as desired.
\end{proof}

\begin{lemma}\label{lemma:nontrivial}
For any $f:\omega_1\times\omega\to\omega$ there are $B\subseteq\omega$
and $\delta<\omega_1$ such that for all $\alpha>\delta$ and $n\in\omega$,
\[
 (\alpha,n)\in\Phi^{-1}(B)\quad\Longleftrightarrow\quad f(\alpha,n)\notin B.
\]
\end{lemma}

\begin{proof}
For each $k\in\omega$, let $F_k=f^{-1}(\{k\})$ and $V_k=\Phi(F_k)$.
By deleting finitely many points from each $V_k$, we may assume that
the $V_k$'s are pairwise disjoint and $V_k\cap(k+1)=\emptyset$.

Decide recursively on $m\in\omega$ whether $m\in B$. If $m\in V_k$,
put $m$ in $B$ iff $k\notin B$. This makes sense since $k$ is unique
and $k<m$. If $m$ belongs to none of the $V_k$'s, leave it out of $B$.

If $k\in B$, then $V_k\cap B=\emptyset$, so $F_k\cap\Phi^{-1}(B)$
is finite. If $k\notin B$, then $V_k\subseteq B$, so
$F_k\setminus\Phi^{-1}(B)$ is finite. Again, pick $\delta$ above the
first coordinates of all the exceptions.
\end{proof}

For each $\alpha<\omega_1$ and $n\in\omega$, pick
\[
 f(\alpha,n)\in S_\alpha\cap R_n
 \quad\text{whenever }S_\alpha\cap R_n\ne\emptyset,
\]
and put $f(\alpha,n)=0$ otherwise. To contradict Lemma~\ref{lemma:nontrivial},
it suffices to show that for each $B\subseteq\omega$ and arbitrarily
large $\alpha<\omega_1$ there is an $n\in\omega$ such that
\[
 (\alpha,n)\in\Phi^{-1}(B)\quad\Longleftrightarrow\quad f(\alpha,n)\in B.
\]

Let us first consider the case $B=R(x)$. Fix $\alpha>\delta_x$.
Since $S_\alpha$ is infinite and meets each $R_n$ in a finite set,
there are infinitely many $n$ such that $S_\alpha\cap R_n\ne\emptyset$.
For each such $n$ we have
\[
 (\alpha,n)\in\Phi^{-1}(R(x))
 \quad\Longleftrightarrow\quad n\in x
 \quad\Longleftrightarrow\quad f(\alpha,n)\in R(x).
\]

Now fix an arbitrary $B\subseteq\omega$. It will suffice to
find a single $x$ such that $\Phi^{-1}(B)$ is ``sufficiently close" to $\Phi^{-1}(R(x))$.

\begin{lemma}[Szyma\'nski and Zhou, see {\cite[p.~730]{St}}]\label{lemma:strongQ}
The sequence $\langle S_\xi:\xi<\omega_1\rangle$ is a strong-$Q$-sequence.
That is, given $z_\xi\subseteq S_\xi$ for each $\xi<\omega_1$, there is
an $x\subseteq\omega$ such that $x\cap S_\xi=^*z_\xi$ for all $\xi<\omega_1$.
\end{lemma}

\begin{proof}
Let $D_\xi=\Phi^{-1}(z_\xi)\cap C_\xi$, $D=\bigcup_{\xi<\omega_1}D_\xi$
and $x=\Phi(D)$. Then for each $\xi<\omega_1$,
\[
 x\cap S_\xi=^*\Phi(D\cap C_\xi)=\Phi(D_\xi)=^*z_\xi\cap S_\xi=z_\xi.
 \qedhere
\]
\end{proof}

For each $\xi<\omega_1$, pick $\alpha_\xi>\max\{\xi,\delta_{S_\xi}\}$
below $\omega_1$ and let $z_\xi=S_\xi\cap\Phi^{-1}(B)(\alpha_\xi)$.
By Lemma~\ref{lemma:strongQ}, fix $x\subseteq\omega$ such that
$x\cap S_\xi=^*z_\xi$ for all $\xi<\omega_1$.

Fix any $\xi>\delta_x$ below $\omega_1$ and put $\alpha=\alpha_\xi$.
By Lemma~\ref{lemma:Rx} and the choice of $x$,
\[
 \Phi^{-1}(R(x))(\alpha)\cap S_\xi
 =x\cap S_\xi=^*z_\xi=\Phi^{-1}(B)(\alpha)\cap S_\xi.
\]
On the other hand, since $\alpha>\delta_{S_\xi}$, the same lemma gives
$C_\alpha\cap\Phi^{-1}(R(S_\xi))=\{\alpha\}\times S_\xi$. Hence
\[
 U:=S_\alpha\cap R(S_\xi)=^*\Phi(\{\alpha\}\times S_\xi).
\]
Applying $\Phi$ to the agreement on $\{\alpha\}\times S_\xi$, we get
$R(x)\cap U=^*B\cap U$.

Since $U$ is infinite and meets each $R_n$ in a finite set, there are
infinitely many $n\in S_\xi$ with $S_\alpha\cap R_n\ne\emptyset$.
For these $n$, the points $f(\alpha,n)$ belong to $U$ and are distinct.
Thus for all but finitely many of these $n$,
\[
 (\alpha,n)\in\Phi^{-1}(B)
 \quad\Longleftrightarrow\quad n\in x
 \quad\Longleftrightarrow\quad f(\alpha,n)\in R(x)
 \quad\Longleftrightarrow\quad f(\alpha,n)\in B.
\]
Since $\alpha>\xi$ and $\xi$ was arbitrarily large, this contradicts
Lemma~\ref{lemma:nontrivial}.

\section{AI disclosure}
The main proof idea is due to ChatGPT 6.3 Astra after we asked it about the existence of non-trivially non-trivial automorphism of $\p(\omega_1)/\fin$ under the assumption that $\p(\omega)/\fin \simeq \p(\omega_1)/\fin$. We then digest and simplify the proof.

\end{document}